\documentclass[a4paper, 11pt]{amsart}
\usepackage{amsfonts, amsmath, amssymb, amsthm}
\usepackage[utf8]{inputenc}
\usepackage[T1]{fontenc}
\usepackage[margin=20mm]{geometry}
\usepackage{hyperref,color, tikz}

\newtheorem{theorem}{Theorem}[section]
\newtheorem{proposition}[theorem]{Proposition}
\newtheorem{lemma}[theorem]{Lemma}
\newtheorem{example}[theorem]{Example}
\newtheorem{corollary}[theorem]{Corollary}
\theoremstyle{definition}
\newtheorem{definition}[theorem]{Definition}
\newtheorem{remark}[theorem]{Remark}
\newcommand{\G}{\mathcal{G}}

\title[Self-injectivity of Steinberg Algebras]{Self-injectivity of Steinberg Algebras}

\usepackage[backend=biber]{biblatex}
\renewbibmacro{in:}{\addcomma\addspace}

\author[A.~Buhphang]{Ardeline Buhphang}
\address[A.~Buhphang]{Department of Mathematics, North-Eastern Hill University, Shillong, India}
\email{ardeline@nehu.ac.in}

\author[L.~O.~Clark]{Lisa Orloff Clark}
\address[L.~O.~Clark]{School of Mathematics and Statistics, Victoria University of Wellington, PO Box 600, Wellington 6140, New Zealand}
\email{lisa.orloffclark@vuw.ac.nz}

\author[R.~Goswami]{Rishabh Goswami}
\address[R.~Goswami]{Department of Mathematics, North-Eastern Hill University, Shillong, India}
\email{rishabhgoswami.math@gmail.com}

\author[B.~Steinberg]{Benjamin Steinberg}
\address[B.~Steinberg]{Department of Mathematics, City College of New York, 160 Convent Avenue, New York, New York 10031, USA}
\email{bsteinberg@ccny.cuny.edu}


\begin{document}

\begin{abstract}
    We study self-injectivity of Steinberg algebras, introducing a categorical notion of self-injectivity of rings with local units. When $R$ is commutative and $R\G$ is categorically left Noetherian, we show that $R\G$ is left self-injective if and only if $R$ is quasi-Frobenius and every isotropy group of $\G$ is finite. We then study Steinberg algebras where the coefficient ring is an infinite unital ring. We show that $R\G$ is unital and left self-injective if and only if $R$ is left self-injective and $\G$ is finite, extending Renault's theorem for self-injectivity of group rings. In addition to this, we show that if the unit space of $\G$ is second countable, then $R\G$ is categorically left self-injective if and only if $R$ is left self-injective and $\G$ is discrete with finite isotropy groups. 
\end{abstract}

\maketitle

\section{Introduction}

Steinberg algebras are a class of algebras associated with ample groupoids. They include group algebras and Leavitt path algebras as special cases and their behaviour reflects both the topology of the underlying groupoid and the group-theoretic properties of the isotropy groups. They were introduced by the fourth author in \cite{Steinberg2010} as a tool to study discrete inverse semigroup algebras and were later studied by the second author in \cite{CFST2014} as a groupoid generalisation of Leavitt path algebras. In \cite{steinberg2018chain} and \cite{philip2026categorical}, several finiteness conditions on groupoid algebras are characterised in terms of discreteness of groupoid together with the corresponding conditions on the isotropy group rings. In this paper, we study Steinberg algebras from the perspective of their self-injectivity. 

\medskip

For group rings, Renault's theorem states that $R[H]$ is left self-injective if and only if $R$ is left self-injective and $H$ is finite \cite{RenaultG}. The situation is slightly different when we pass from groups to ample groupoids. Since a Steinberg algebra is not always unital, though it has local units, the existing results for self-injective rings may not be valid here. To address this, we introduce the concept of \emph{categorical self-injectivity}, which aligns with the classical concept when the algebra is unital. We observe that the topology of the unit space can affect self-injectivity in ways that have no counterpart for group rings. For instance, Pierce's characterisation of self-injective rings of locally constant functions states that for an infinite compact, Hausdorff and totally disconnected space $X$ and for a field $K$, the ring $C(X,K)$ is self-injective precisely when $K$ is a finite field and $X$ is extremally disconnected \cite{Pierce67}. Thus, a classification must account for both the underlying ring and the topology of the unit space. 

\medskip

We work with unitary modules over rings with local units. We define a ring to be categorically left self-injective if every finitely generated projective unitary left module is injective. This condition agrees with ordinary left self-injectivity for unital rings and is also preserved under Morita equivalence, which accounts for the occurrence of matrix rings in the orbit decomposition of a discrete groupoid algebra. Proposition~\ref{l:sum} establishes an extension criterion for categorical left self-injectivity and shows that the condition is preserved by arbitrary direct sums of rings with local units. By Proposition~\ref{p:selfinj=catselfinj}, we obtain that if the ring is categorically left Noetherian, then it is categorically left self-injective if and only if it is left self-injective. We also establish a finitely generated version of Baer's criterion (Theorem~\ref{BaerCLN}) and extended Bass's theorem to rings with local units, such that a ring $R$ with local units is categorically left Noetherian if and only if every direct sum of injective unitary $R$-modules is injective (Theorem~\ref{bass-categorical-noetheria}).

\medskip

With this discussion, we turn to Steinberg algebras. Our first classification concerns categorically left Noetherian Steinberg algebras over a commutative ring. Suppose that $R$ is a commutative ring with identity and $\G$ is an ample groupoid. We show that if the Steinberg algebra $R\G$ is categorically left Noetherian, then it is self-injective if and only if $R$ is quasi-Frobenius and every isotropy group of $\G$ is finite (Theorem~\ref{global-local theorem}). Thus, for these algebras, self-injectivity is determined entirely by the coefficient ring and the isotropy groups of $\G$. We also deduce that a left self-injective Steinberg algebra is categorically left Noetherian if and only if it is categorically left Artinian (Corollary~\ref{corollary:noetherian=artinian}).

\medskip

Moving further, we obtain another characterisation of self-injectivity of Steinberg algebras when the underlying ring is infinite. For an infinite unital ring $R$ and an ample groupoid $\G$ that is not necessarily Hausdorff and has a compact unit space $\G^{(0)}$, we prove in Theorem~\ref{thm:sifinite} that $R\G$ is left self-injective if and only if $R$ is left self-injective and $\G$ is finite. More generally, Corollary~\ref{c:clsi.second_countable} shows that for an infinite unital ring $R$ and a Hausdorff ample groupoid $\G$ whose unit space $\G^{(0)}$ is second countable then $R\G$ is categorically left self-injective if and only if $R$ is left self-injective and $\G$ is discrete with finite isotropy groups. Furthermore, motivated by Pierce's result in \cite{Pierce67} on self-injectivity of $C(X,K)$, we prove in Proposition~\ref{p:stonean} that for a Hausdorff ample groupoid $\G$ with compact unit space and a unital ring $R$, a necessary condition for left self-injectivity of $R\G$ is that the unit space $\G^{(0)}$ is extremally disconnected. 

\medskip

The paper is organised as follows. Section~\ref{sec:csi-rings} develops the ring theoretic tools used throughout the paper. Section~\ref{section:self-inj-st-alg} presents the preliminaries associated with Steinberg algebras and characterises self-injective Steinberg algebras under categorically Noetherian condition. Finally, in Section~\ref{sec:st-alg-infinite} we focus on the case of Steinberg algebras where the coefficient ring is infinite and characterise those that are self-injective and categorically self-injective.

\section{Categorically self-injective rings}\label{sec:csi-rings}

Throughout this section, rings are associative but not necessarily commutative. Our aim is to generalise self-injectivity to rings with local units. We first recall the definition of categorically left Noetherian (Artinian) rings from \cite[Section~4.2]{abrams2017leavitt} and characterise them in terms of direct sums of injective modules. We then introduce categorical left self-injectivity and show that the two notions of left self-injectivity and categorical left self-injectivity coincide over a categorically left Noetherian ring. We end the section with a theorem showing that categorical self-injectivity is a Morita invariant property, and that a direct sum of rings is categorically left self-injective whenever each summand is categorically left self-injective.

\begin{definition}
A ring $R$ with local units is said to be \emph{categorically left (resp.~right) Noetherian} if every finitely generated unitary left (resp.~right) $R$-module is Noetherian. 
\end{definition}

\begin{definition}
    A ring $R$ with local units is said to be \emph{categorically left (resp.~right) Artinian} if every finitely generated unitary left (resp.~right) $R$-module is Artinian. 
\end{definition}

\begin{remark}
    If $R$ is unital, then the categorical left Noetherian condition agrees with the usual left Noetherian condition. Indeed, if $R$ is left Noetherian in the usual sense, then every finitely generated left $R$-module is a quotient of a finite direct sum of copies of $_RR$, and hence is Noetherian. Conversely, if $R$ is categorically left Noetherian, then $_RR$ is Noetherian, since it is finitely generated by $1$. Thus $R$ is left Noetherian in the usual sense. The same argument applies for the Artinian condition. 
\end{remark}

\begin{theorem}\label{BaerCLN}
    Let $R$ be a categorically left Noetherian ring with local units. A unitary left $R$-module $E$ is injective if and only if every $R$-homomorphism $f\colon L\to E$ from a finitely generated left ideal $L$ of $R$ extends to an $R$-homomorphism $h\colon R\to E$. 
\end{theorem}

\begin{proof}
    Suppose first that $E$ is injective. Let $L$ be a finitely generated left ideal of $R$ and let $f\colon L \to E$ be an $R$-module homomorphism. From \cite[Proposition~4.3.3]{abrams2017leavitt} we obtain that $f$ can be extended further to $R$-homomorphism $h\colon R \to E$ such that $h|_L = f$.

    Conversely, suppose that every $R$-homomorphism from a finitely generated left ideal of $R$ to $E$ extends to an $R$-homomorphism $R \to E$. We shall prove that the same extension property holds for arbitrary left ideals of $R$. By Baer's criterion for rings with local units \cite[Proposition~4.3.3]{abrams2017leavitt}, this will imply that $E$ is injective.

    Let $I$ be a left ideal of $R$, and let $f_0\colon I \to E$ be and $R$-module homomorphism. Consider the set \[ \mathcal S := \{(J,f): I\subseteq J\subseteq R,\; J\text{ is a left ideal of }R, \; f\colon J\to E\text{ is an }R\text{-homomorphism extending }f_0\}. \]

    We order $\mathcal S$ by declaring that $(J_1,f_1)\leq (J_2,f_2)$ if $J_1\subseteq J_2$ and $f_2|_{J_1}=f_1$. Every chain in $\mathcal S$ has an upper bound. Indeed, if $\{(J_\alpha,f_\alpha)\}$ is a chain, set $J=\bigcup_\alpha J_\alpha.$ Then $J$ is a left ideal of $R$. Define $f\colon J\to E$ by $f(x)=f_\alpha(x)$ whenever $x\in J_\alpha$. This is well-defined because the family is a chain. Thus $(J,f)$ is an upper bound. Hence, by Zorn's lemma, $\mathcal S$ has a maximal element $(K,g)$.

    We claim that $K=R$. Suppose, for contradiction, that $K \neq R$. Choose $r \in R\setminus K$. Since $R$ has local units, there exists an idempotent $e \in R$ such that $er = r = re$. Setting $L = K + Rr$, then $L$ is a left ideal of $R$, and $K \subsetneq L$. Note that $Rr = R(er) = (Re)r$ implies that every element in $Rr$ can be expressed as $xr$, $x \in Re$.

    Define $T = \{x \in Re: xr \in K\}$, then $T$ is a left ideal of $R$. Since $Re$ is generated by $e$ as a left $R$-module, $Re$ is finitely generated $R$-module. Since $R$ is categorically left Noetherian, $Re$ is Noetherian. Therefore, the submodule $T\subseteq Re$ is finitely generated. Let $\varphi\colon T\to E$ given by $\varphi(x) = g(xr)$. By hypothesis, since $T$ is a finitely generated left ideal of $R$, $\varphi$ extends to an $R$-homomorphism $\Phi \colon R \to E$ such that $\Phi|_T = \varphi$.

    Since every element of $L=K+Rr$ can be written as $y+xr$, where $y\in K$ and $x \in Re$. We now define a map $h\colon L \to E$ given by $h(y+xr) = g(y)+\Phi(x)$. Clearly, $h$ is an $R$-homomorphism extending $g$ such that $h|_K = g$. Furthermore, $h|_I = g|_I = f_0$, implies $(L,h) \in \mathcal S$. This contradicts the maximality of $(K,g)$.

    Hence $K=R$. Therefore, for any arbitrary left ideal $I$ of a ring $R$, any $R$-homomorphism $f\colon I \to E$ extends to an $R$-homomorphism $g\colon R \to E$ such that $g|_I = f$.  By Baer's criterion for rings with local units \cite[Proposition~4.3.3]{abrams2017leavitt}, $E$ is injective.    
\end{proof}

We next consider the direct sum of injective modules over categorically Noetherian rings. This is an analogue, for rings with local units of Bass's criterion for Noetherian rings in the unital setting. We use  the corresponding criterion for locally finitely generated Grothendieck categories (\cite[Chapter~V, Lemma~2.5]{Stenstr_m_1975}) and then specialise it to the category of unitary modules over a ring with local units. 

\begin{remark}\label{unitary-grothendieck}
Let $R$ be a ring with local units, and let $\mathcal M_u$ denote the category of unitary left $R$-modules. It is known that $\mathcal M_u$ is a Grothendieck category; see \cite[Section~2, p.~5]{Fazelpour_2024} and the references cited therein. Moreover,  $\mathcal M_u$ is locally finitely generated. Indeed, the family $\{Re: e^2 = e \in R\}$ generates $\mathcal M_u$: if $M\in \mathcal M_u$ and $0 \neq m \in M$, then there exists an idempotent $e \in R$ such that $em =m$, and the map $Re \to M$ given by $re \mapsto rem$ has an image containing $m$. Since each $Re$ is generated by $e$, this gives a set of finitely generated generators for $\mathcal M_u$.
\end{remark}

\begin{definition}\cite[Chapter~V]{Stenstr_m_1975}
    Let $\mathcal C$ be a Grothendieck category. An object $N \in \mathcal C$ is called Noetherian if every ascending chain of sub-objects of $N$ stabilises. The category $\mathcal C$ is called \emph{locally Noetherian} if it has a set of generators consisting of Noetherian objects. 
\end{definition}

\begin{lemma}\label{locally-noetherian-unitary-criterion}
Let $R$ be a ring with local units, and let $\mathcal M_u$ denote the category of unitary left $R$-module. Then $\mathcal M_u$ is locally Noetherian if and only if every finitely generated object of $\mathcal M_u$ is Noetherian.
\end{lemma}

\begin{proof}

    Recall that $\mathcal M_u$ is a locally finitely generated Grothendieck category and that the family $\{Re: e^2 = e\in R\}$ is a set of finitely generated generators. Suppose first that every finitely generated object of $\mathcal M_u$ is Noetherian (i.e., every finitely generated unitary left $R$-module is Noetherian). Since each $Re$ is finitely generated, each $Re$ is Noetherian. This $\mathcal M_u$ has a set of Noetherian generators. Hence $\mathcal M_u$ is locally Noetherian.

    Conversely, assume that $\mathcal M_u$ is locally Noetherian. Then there is a set $\{G_\lambda:\lambda\in \Lambda\}$ of Noetherian generators of $\mathcal M_u$. Let $M$ be a finitely generated unitary left $R$-module (i.e., $M$ is a finitely generated object of $\mathcal M_u$). Since $\{G_\lambda:\lambda\in\Lambda\}$ generates $\mathcal M_u$, the canonical morphism $$\bigoplus_{\lambda\in\Lambda}\bigoplus_{f\in \operatorname{Hom}_{\mathcal M_u}(G_\lambda,M)}G_\lambda\to M$$ is an epimorphism, where the copy of $G_\lambda$ indexed by $f$ is mapped to $M$ through $f$. Denote this epimorphism simply by $\bigoplus_{\alpha\in A}G_{\lambda_\alpha}\to M$. For each finite subset $F\subseteq A$, let $M_F$ be the image in $M$ of the finite subcoproduct $\bigoplus_{\alpha\in F}G_{\lambda_\alpha}$. Then the submodules $M_F$ form a directed family, because $M_{F_1}$ and $M_{F_2}$ are both contained in $M_{F_1\cup F_2}$. Moreover, $\bigcup_F M_F=M$. Indeed, let $m\in M$. Since the morphism $\bigoplus_{\alpha\in A}G_{\lambda_\alpha}\to M$ is an epimorphism, $m$ is the image of some element of $\bigoplus_{\alpha\in A}G_{\lambda_\alpha}$. But every element of this coproduct has only finitely many nonzero components, so it belongs to a finite subcoproduct $\bigoplus_{\alpha\in F}G_{\lambda_\alpha}$ for some finite subset $F\subseteq A$. Hence $m\in M_F$.

    Since $M$ is finitely generated, say by $m_1,\ldots,m_t$, each $m_i$ belongs to some $M_{F_i}$ with $F_i\subseteq A$ finite. Taking $F=F_1\cup\cdots\cup F_t$, we get $m_1,\ldots,m_t\in M_F$, and hence $M_F=M$. Therefore $M$ is a quotient of a finite direct sum $G_{\lambda_1}\oplus\cdots\oplus G_{\lambda_n}$. Since each $G_{\lambda_i}$ is Noetherian, this finite direct sum is Noetherian, and so its quotient $M$ is Noetherian.
\end{proof}

\begin{remark}\label{CLN-locally-noetherian-relation}
    The preceding lemma translates the categorical left Noetherian condition into the language of Grothendieck categories. Indeed, by definition, $R$ is categorically left Noetherian precisely when every finitely generated unitary left $R$-module is Noetherian. Since the finitely generated unitary left $R$-modules are exactly the finitely generated objects of $\mathcal M_u$, Lemma~\ref{locally-noetherian-unitary-criterion} shows that $R$ is categorically left Noetherian if and only if $\mathcal M_u$ is locally Noetherian.
\end{remark}

\begin{proposition}[Stenstr\"om~{\cite[Proposition 4.3]{Stenstr_m_1975}}]\label{stenstrom-bass-papp}
    Let $\mathcal C$ be a locally finitely generated Grothendieck category. Then $\mathcal C$ is locally Noetherian if and only if arbitrary coproducts of injective objects in $\mathcal C$ are injective.
\end{proposition}

\begin{theorem}\label{bass-categorical-noetheria} 
    Let $R$ be a ring with local units. Then $R$ is categorically left Noetherian if and only if, for every family 
    $\{M_\lambda:\lambda\in\Lambda\}$ of injective unitary left $R$-modules, the direct sum $\bigoplus_{\lambda\in\Lambda}M_\lambda$ is injective. 
\end{theorem}

\begin{proof} 
    Let $M_u$ denote the category of unitary left $R$-modules. By Remark~\ref{unitary-grothendieck}, $\mathcal M_u$ is a locally finitely generated Grothendieck category. Therefore Proposition~\ref{stenstrom-bass-papp} applies to $\mathcal M_u$. Suppose first that $R$ is categorically left Noetherian. By Remark~\ref{CLN-locally-noetherian-relation}, $\mathcal M_u$ is locally Noetherian. Hence, by Proposition~\ref{stenstrom-bass-papp}, arbitrary coproducts of injective objects in $\mathcal M_u$ are injective. Since coproducts in $\mathcal M_u$ are the usual direct sums of unitary modules, it follows that for every family $\{M_\lambda:\lambda\in\Lambda\}$ of injective unitary left $R$-modules, the direct sum $\bigoplus_{\lambda\in\Lambda}M_\lambda$ is injective. Conversely, suppose that for every family 
    $\{M_\lambda:\lambda\in\Lambda\}$ of injective unitary left $R$-modules, the direct sum $\bigoplus_{\lambda\in\Lambda}M_\lambda$ is injective. Equivalently, arbitrary coproducts of injective objects in $\mathcal M_u$ are injective. By Proposition~\ref{stenstrom-bass-papp}, $\mathcal M_u$ is locally Noetherian. Therefore, by Remark~\ref{CLN-locally-noetherian-relation}, $R$ is categorically left Noetherian. 
\end{proof}

\subsection{Categorically self-injective rings}

We now introduce the class of categorically left self-injective rings which is bigger than the class of left self-injective rings. Throughout this subsection, all rings are with local units and all modules are assumed to be unitary. For the definition of left self-injective rings we refer to Definition 4.3.1 in \cite{abrams2017leavitt}.

\begin{definition}
    Let $R$ be a ring with local units. We say that $R$ is \emph{categorically left self-injective} if every finitely generated projective left $R$-module is injective.
\end{definition}

\begin{remark}
    If $R$ is unital, then this definition agrees with the usual notion of left self-injectivity. Indeed, if ${}_RR$ is injective, then every finitely generated projective left $R$-module is a direct summand of a finite direct sum of copies of ${}_RR$, and hence is injective. Conversely, since ${}_RR$ is finitely generated projective, categorical left self-injectivity implies that ${}_RR$ is injective.
\end{remark}

\begin{proposition}\label{CSI-corner-Baer}
    Let $R$ be a ring with local units. The following are equivalent:
    
    \begin{enumerate}
    \item $R$ is categorically left self-injective.
    \item For all idempotents $e,f\in R$, every $R$-homomorphism $\theta\colon I\to Rf$, where $I$ is a left ideal of $Re$, extends to an $R$-homomorphism $\Theta\colon Re\to Rf$.
    \end{enumerate}

\end{proposition}

\begin{proof}
    Suppose first that $R$ is categorically left self-injective. Let $e,f\in R$ be idempotents, let $I\subseteq Re$ be a left ideal, and let $\theta\colon I\to Rf$ be an $R$-homomorphism. Since $Rf$ is a finitely generated projective unitary left $R$-module, it is injective by categorical left self-injectivity. Therefore $\theta$ extends along the inclusion $I\hookrightarrow Re$ to an $R$-homomorphism $\Theta\colon Re\to Rf$.

    \medskip

    Conversely, let $P$ be a finitely generated projective unitary left $R$-module. Write $ P=Rm_1+\cdots+Rm_n. $ Since $P$ is unitary and $R$ has local units, for each $i$ there exists an idempotent $e_i\in R$ such that $e_im_i=m_i$. Consider the $R$-homomorphism $ \pi\colon Re_1\oplus\cdots\oplus Re_n\longrightarrow P $ given by $ \pi(r_1e_1,\ldots,r_ne_n)=r_1e_1m_1+\cdots+r_ne_nm_n.$ This map is surjective. Since $P$ is projective, $\pi$ splits. Hence $P$ is a direct summand of $Re_1\oplus\cdots\oplus Re_n$. Therefore, in order to prove that $P$ is injective, it is enough to prove that $Rf$ is injective for every idempotent $f\in R$. 

    \medskip
    
    Fix an idempotent $f\in R$. By Baer's criterion for rings with local units~\cite[Proposition~4.3.3]{abrams2017leavitt}, it is enough to show that every $R$-homomorphism from a left ideal of $R$ to $Rf$ extends to $R$. Let $A$ be a left ideal of $R$, and let $\phi\colon A\to Rf$ be an $R$-homomorphism. Consider $\mathcal S= \{(C,\psi): A\subseteq C\subseteq R,\ C\text{ is a left ideal of }R,\ \psi\colon C\to Rf\text{ is an }R\text{-homomorphism with }\psi|_A=\phi\}$. The set $\mathcal S$ is nonempty, since $(A,\phi)\in\mathcal S$. We partially order $\mathcal S$ by extension: $(C,\psi)\leq (C',\psi')$ if $C\subseteq C'$ and $\psi'|_C=\psi$. Let $\{(C_\alpha,\psi_\alpha)\}_{\alpha\in\Omega}$ be a chain in $\mathcal S$. Set $C=\bigcup_{\alpha\in\Omega}C_\alpha$. Since the $C_\alpha$ form a chain of left ideals, $C$ is again a left ideal of $R$ and contains $A$. Define $\psi\colon C\to Rf$ by $\psi(c)=\psi_\alpha(c)$ whenever $c\in C_\alpha$. This is well-defined: if $c\in C_\alpha\cap C_\beta$, then one of $C_\alpha,C_\beta$ contains the other, and the corresponding maps agree on the smaller domain. Thus $(C,\psi)\in\mathcal S$ is an upper bound for the chain. Hence, by Zorn's lemma, $\mathcal S$ has a maximal element, say $(C,\psi)$. We claim that $C=R$. Suppose not. Choose $b\in R\setminus C$. Since $R$ has local units, there exists an idempotent $e\in R$ such that $eb=b$. 

    \medskip
    
    Define $J=\{x\in Re:xb\in C\}. $ Then $J$ is a left $R$-submodule of $Re$. Define $\eta\colon J\to Rf$ by $\eta(x)=\psi(xb)$. This is an $R$-homomorphism. By hypothesis, $\eta$ extends to an $R$-homomorphism $\eta'\colon Re\to Rf$. Now define $\psi'\colon C+Rb\to Rf$ as follows. Since $Rb=(Re)b$, every element of $C+Rb$ can be written as $c+xb$ with $c\in C$ and $x\in Re$. Set $\psi'(c+xb)=\psi(c)+\eta'(x)$. This map is well-defined. Indeed, if $c+xb=c'+x'b$, then $(x-x')b=c'-c\in C$, so $x-x'\in J$. Hence $\eta'(x-x')=\eta(x-x')=\psi((x-x')b)=\psi(c'-c)$. Therefore $\psi(c)+\eta'(x)=\psi(c')+\eta'(x')$. Thus $\psi'$ is a well-defined $R$-homomorphism extending $\psi$. But $b=eb\in C+Rb$ and $b\notin C$, so $C\subsetneq C+Rb$. This contradicts the maximality of $(C,\psi)$. Hence $C=R$. Therefore $\phi$ extends to an $R$-homomorphism $R\to Rf$. By Baer's criterion for rings with local units, $Rf$ is injective. Thus $Re_i$ is injective for each $i$. Hence the finite direct sum $Re_1\oplus\cdots\oplus Re_n$ is injective, and since $P$ is a direct summand of it, $P$ is injective. Therefore every finitely generated projective unitary left $R$-module is injective. Hence $R$ is categorically left self-injective. 
\end{proof}

\begin{remark}\label{r:cat.self.inj}
    The second paragraph of the above proof shows that $R$ is categorically left self-injective if and only if $Re$ is injective for each idempotent $e\in R$. Consequently, if $R$ is left self-injective then $R$ is categorically left self-injective. 
\end{remark}

\begin{proposition}\label{p:selfinj=catselfinj}
    If $R$ is a categorically left Noetherian ring, then $R$ is left self-injective if and only if $R$ is categorically left self-injective.
\end{proposition}

\begin{proof}
    $(\Rightarrow)$ Suppose $R$ is left self-injective,  $e,f$ are idempotent elements of $R$ and $\varphi\colon I \to Rf$ an $R$-homomorphism from a left subideal $I$ of $Re$ to $Rf$. Since $Rf$ is a direct summand in $R$ it is injective.  Hence $\varphi$ can be extended to a homomorphism from $Re$ to $Rf$.
    
    $(\Leftarrow)$ Since $R$ is categorically left Noetherian, we take a finitely generated left ideal $F=Ra_1 + \dots Ra_n$ of $R$ and suppose that $\psi\colon F \to R$ is an $R$-homomorphism. We must show that $\psi$ can be extended by Theorem~\ref{BaerCLN}. As $R$ is locally unital, for $a_1, \dots , a_n$, there exists an idempotent $e$ of $R$, such that $a_ie=a_i=ea_i$, for each $i=1, \dots , n$. So $F=\sum Ra_ie \subseteq Re$. Again, $\psi(F)$ is finitely generated and so by a similar argument, there exists an idempotent $f \in R$, such that $\psi(F) \subseteq Rf$. By hypothesis, there exists $\Psi\colon Re \to Rf$ such that $\Psi_{|F}=\psi$. Let $\pi\colon R \to Re$ denote the projection map and $j\colon Rf \hookrightarrow R$ denote the inclusion map. Then $j \circ \Psi \circ \pi$ is an extension of the given $R$-homomorphism $\psi\colon F \to R$.
\end{proof}

    One of the observations about this class of rings is that categorically left self-injectivity is a Morita invariant property, that is, if $R$ and $S$ are two rings with local units which are Morita equivalent, then $R$ is categorically left self-injective if and only if $S$ is categorically left self-injective. In order to prove this result, we first recall the following definition which is found in \cite{abrams1983morita} and studied in \cite{anh1987morita} and  \cite{Fazelpour_2024}.

\begin{definition}
  Let $R$ and $S$ be rings with local units. We say that $R$ and $S$ are Morita equivalent if their respective categories of unitary left modules are equivalent.   
\end{definition}

\begin{theorem}\label{morita self-inj}
    Being categorically left self-injective is a Morita invariant property for rings with local units.
\end{theorem}

\begin{proof}
    Let $R$ and $S$ be two rings with local units which are Morita equivalent and suppose that $\mathcal{M}_u(R)$ and $\mathcal{M}_u(S)$ are their respective categories of unitary left modules which are Morita equivalent via $F\colon \mathcal{M}_u(R) \to \mathcal{M}_u(S)$ with quasi-inverse $G\colon \mathcal{M}_u(S) \to \mathcal{M}_u(R)$. Assume first that $R$ is categorically left self-injective. Let $P$ be a finitely generated, projective unitary left $S$-module. Since $G$ is an equivalence, $G(P)$ is a finitely generated, projective, unitary left $R$-module which is injective in $\mathcal{M}_u(R)$ by assumption. As equivalence preserves injectivity, hence $P \cong F(G(P))$ is injective in $\mathcal{M}_u(S)$ and so $S$ is categorically left self-injective. The converse follows by applying the same argument to the quasi-inverse $G$.
\end{proof}

\begin{proposition}\label{l:sum}
    If $R=\bigoplus_{j\in J}R_j$ is a direct sum of rings with local units, then  $R$ is categorically left self-injective if and only if each $R_j$ is categorically left self-injective.
\end{proposition}

\begin{proof}
    Suppose that $R$ is categorically left self-injective and that $e\in R_j$ is an idempotent.  Let $\theta\colon I\to R_je$ be an $R_j$-module homomorphism with $I\subseteq R_j$ a left ideal.  Then $Re=R_je$, $I$ is a left ideal of $R$ and we can view $\theta$ as an $R$-module homomorphism $I\to Re$.  This has an extension $\Theta\colon R\to R_je$, and $\Theta|_{R_j}\colon R_j\to R_je$ is an $R_j$-linear extension of $\theta$.   Therefore, $R_je$ is an injective $R_j$-module, and so $R_j$ is categorically self-injective, as $e$ was arbitrary.

    For the converse, let $e\in R$ be an idempotent. Write $e=e_{j_1}+\cdots+e_{j_n}$ with $e_{j_i}\in R_{j_i}$ and note that the $e_{j_i}$ are orthogonal idempotents.  Then $Re=\bigoplus_{i=1}^nRe_{j_i}$, and so it suffices to show that each $R{e_{j_i}}=R_{j_i}e_{j_i}$ is injective as an $R$-module since finite direct sums of injective modules are injective.  So resetting notation, we are reduced to showing that if $f\in R_j$ is an idempotent, then $Rf=R_jf$ is injective as an $R$-module.   Let $\theta\colon I\to R_jf$ be an $R$-module homomorphism with $I$ a left ideal of $R$.   Set $I'=I\cap R_j$, a left ideal of $R_j$.  Let $\pi_j\colon R\to R_j$ be the projection. We claim that  if $r\in I$, then $\pi_j(r)\in I'$ and $\theta(r)=\theta\pi_j(r)$.  Indeed, setting $t=\pi_j(r)$, we have $r= s+t$ with  $s\in \bigoplus_{i\neq j}R_i$. Choose an idempotent $f'\in R_j$ with $f'\theta(r)=\theta(r)$ and $f't=t$ using that $R_j$ has local units.  Then $t=f's+f't=f'r\in I\cap R_j=I'$ and $\theta(r) = f'\theta(r)=\theta(f's+f't) = \theta(t)=\theta\pi_j(r)$.   Since $R_j$ is categorically self-injective, there is an $R_j$-module homomorphism $\Theta\colon R_j\to R_jf$ extending $\theta|_{I'}$.    Then $\Theta\circ\pi_j\colon R\to R_jf$ is an $R$-module homomorphism and $\Theta\pi_j(r) = \theta(\pi_j(r))=\theta(r)$ for $r\in I$ by our previous observations. Thus every $Re$ is injective and hence every finitely generated projective $R$-module is injective by Remark~\ref{r:cat.self.inj}.
\end{proof}

\section{Self-injective Steinberg Algebras}\label{section:self-inj-st-alg}

    In this section we apply the ring-theoretic results from Section~2 to Steinberg algebras. Our main objective is to link the three concepts of left self-injectivity, categorical left self-injectivity and local self-injectivity under the hypothesis of categorical left Noetherianity.   

\medskip 

    In general, for rings with local units categorical left Noetherianity need not coincide with categorical right Noetherianity. However, if $R \cong R^{op}$, then $R$ is categorical left Noetherian if and only if it is categorical right Noetherian. This applies in particular to rings with an involution such as groupoid algebras over a commutative ring. Therefore, in this section, we drop the adjective `left (right)' and simply talk about categorical Noetherian Steinberg algebras. Likewise, the left and right Artinian conditions coincide for a ring $R$ satisfying $R \cong R^{op}$, and we refer to such a ring as categorical Artinian ring.

\medskip 

    Using the characterization of categorically Noetherian Steinberg algebras due to Philip, we obtain a global-local criterion on the Steinberg algebra. In this criterion, we also showcase the associated properties of the underlying ring and that of the underlying ample groupoid.

\medskip

    We begin by recalling some basic terminology concerning ample groupoids and Steinberg algebras that will be used throughout Sections 3 and 4. Our notations and conventions follow \cite[Section 2.1]{philip2026categorical}. A \emph{groupoid} $\mathcal{G}$ is a small category in which every morphism is invertible. We identify the objects of $\mathcal{G}$ with the corresponding identity morphisms and denote the set of units by $\mathcal{G}^{(0)}$. For $\gamma \in \mathcal{G}$, the domain and range maps are given by 
    \[d(\gamma)=\gamma^{-1}\gamma \; \; \; \text{and} \; \; \; r(\gamma)= \gamma \gamma^{-1}.  \]

    A groupoid $\mathcal{G}$ is called a \emph{topological groupoid} if $\mathcal{G}$ is equipped with a topology for which inversion $\G \to \G$ and multiplication $\G^2 \to \G$ are continuous. We give $\G^{(0)}$ the subspace topology from $\G$. A topological groupoid $\mathcal{G}$ is called \emph{\'etale} if the maps $d, r \colon  \mathcal{G} \to \mathcal{G}^{(0)}$ are local homeomorphisms. An open subset $B \subseteq \mathcal{G}$ is called a \emph{open bisection} if the restrictions $d|_B$ and $r|_B$ are injective. An \'etale groupoid is called \emph{ample} if $\mathcal{G}^{(0)}$ is Hausdorff and $\mathcal{G}$ has a basis consisting of compact open bisections. We do not assume that $\mathcal{G}$ itself is Hausdorff unless explicit stated.

\medskip

We shall use the following notations:

\[\mathcal{G}_U = d^{-1}(U), \; \; \mathcal{G}^U=r^{-1}(U) \]

\medskip

Let $R$ be a ring with identity,  not necessarily commutative, and let $\mathcal{G}$ be an ample groupoid. The \emph{Steinberg algebra} $R\mathcal{G}$ is the left $R$-submodule of the $R$-module of all functions from $\mathcal{G}$ to $R$ generated by the characteristic functions $1_B$ of compact open bisections $B \subseteq \mathcal{G}$. Multiplication is given by the convolution:
\[(f*g)(\gamma) := \sum_{\alpha, \beta \in \mathcal{G}, \alpha\beta =\gamma} f(\alpha)g(\beta), \; \; \gamma \in \mathcal{G}.\]
 For every compact open subset $U$ of $\mathcal{G}^{(0)}$, the characteristic function $1_U$ is an idempotent element of $R\mathcal{G}$. Moreover, the family $\{1_U: U \subseteq \mathcal{G}^{(0)} \; \text{is compact and open}\}$ forms a set of local units for $R\mathcal{G}$. In particular, $R\mathcal{G}$ is unital whenever $\mathcal{G}^{(0)}$ is compact, in which case its identity is $1_{\mathcal{G}^{(0)}}$.
We note that many earlier references, like~\cite{Steinberg2010}, assume that the coefficient ring $R$ is commutative, but this is not necessary and is not assumed in more recent papers like~\cite{steinberg2026neumann,steinberg2026homologicalcharacterizationafgroupoids}.  The paper~\cite{GS2021} defines Steinberg algebras with coefficients in a sheaf of rings, and coefficients in a noncommutative ring is the special case of a constant sheaf of rings $R\times \mathcal G^{(0)}\to \mathcal G^{(0)}$ with action $g(r,d(g)) = (r,r(g))$ for $r\in R$ and $g\in \mathcal G$.

\medskip

For $x \in \mathcal{G}^{(0)}$, the \emph{isotropy group} at $x$ is 
\[\mathcal{G}_x^x \; = \; \{\gamma \in \mathcal{G} \mid d(\gamma) = x = r(\gamma)\}\]
 while the orbit of $x$ is 
 \[O_x = \{r(\gamma) \mid \gamma \in \mathcal{G}, \; d(\gamma)=x\}.\]
A subset $U \subseteq \mathcal{G}^{(0)}$ is called \emph{invariant} if $d^{-1}(U)=r^{-1}(U)$, or equivalently if $U$ is a union of orbits. For $U \subseteq \mathcal{G}^{(0)}$, we write $\mathcal{G}|_U = d^{-1}(U) \cap r^{-1}(U)$. for the reduction of $\mathcal{G}$ to $U$. If $U$ is compact and open, then $\mathcal{G}|_U$ is again an ample groupoid and $1_U (R\mathcal{G})1_U \cong R(\mathcal{G}|_U)$. We shall use these notions repeatedly in describing the local structure of $R\mathcal{G}$ and the decomposition along the orbits of $\mathcal{G}$.

\medskip

For the orbit decompositions used below we shall use the following matrix notation. If $S$ is a ring and $I$ is an arbitrary index set, we denote by $M_I(S)$ the ring of $I \times I$ matrices over $S$ having only finitely many nonzero entries. When $I$ is finite, this is the full matrix ring over $S$. When $I$ is infinite, $M_I(S)$ is generally nonunital but has local units when $S$ does. This notation will be used in the decomposition of Steinberg algebras associated to discrete groupoids, where the index set arise from the orbits of $\mathcal{G}$. We now recall the standard decompositions of Steinberg algebras over invariant clopen subsets \cite{philip2026categorical} and compact open corners \cite{steinberg2026neumann}.

\medskip

\begin{lemma}\label{decomlem}
    Let $R$ be a commutative ring with identity and  $\mathcal{G}$ be an ample groupoid. 
    \begin{enumerate}
        \item If $\mathcal{G}^{(0)} = \bigsqcup\limits_{\alpha \in J} U_{\alpha}$, where each $U_{\alpha}$ is a clopen invariant subset of $\mathcal{G}^{(0)}$. Then \[R\mathcal{G} \; = \bigoplus_{\alpha \in J}R\mathcal{G}|_{U_\alpha} \; = \bigoplus_{\alpha \in J} R\mathcal{G}_{U_\alpha}.\]
        \item If $U \subseteq  \mathcal{G}^{(0)}$ is compact open, then
    \[1_U R(\mathcal{G})1_U \cong R(\mathcal G|_U).\]
    \end{enumerate}
\end{lemma}

\begin{definition}
 A Steinberg algebra $A:= R\mathcal{G}$ is said to be \emph{locally self-injective} if for every compact open subset $U \subseteq \mathcal G^{(0)}$, the unital ring $A_U = 1_U R(\mathcal G) 1_U $
is self-injective as a left (right) module over itself.
\end{definition}

\begin{lemma}[Theorem 5.1, \cite{philip2026categorical}]\label{CLN-Philip}
    Let $R$ be a commutative ring with identity and let $\mathcal{G}$ be an ample groupoid. Then $R\mathcal{G}$ is categorically  Noetherian, if and only if $\mathcal{G}$ is discrete and $R[\mathcal{G}_x^x]$ is left Noetherian, for all $x \in \mathcal{G}^{(0)}$. Moreover, 
    \[R\mathcal{G} \cong \bigoplus_{\alpha \in J} M_{O_{\alpha}}(R[\mathcal{G}_{x_{\alpha}}^{x_{\alpha}}])\] where $\{O_{\alpha}: \alpha \in J\}$ is the set of orbits and $x_\alpha \in O_\alpha$.
\end{lemma}

Before stating our main result, we recall some standard facts concerning quasi-Frobenius rings. A unital ring $R$ is quasi-Frobenius or simply QF if it is left Noetherian and left self-injective, equivalently if $R$ is left Artinian and left self-injective. The corresponding right-sided conditions are equivalent as well (see \cite{lam2012lectures}). 

\medskip

Every semisimple Artinian ring is quasi-Frobenius. A standard example of a quasi-Frobenius ring which is not semisimple is $K[x]/(x^n)$, with $n \geq 2$ and $K$ a field. Two standard facts that hold for quasi-Frobenius rings are that (i) Finite matrix rings over quasi-Frobenius rings and (ii) finite direct sums of quasi-Frobenius rings are again quasi-Frobenius.

\medskip

The following lemma combines two results from Connell’s paper and is needed to prove some implications in Theorem \ref{global-local theorem} which is the main theorem of this section.

\begin{lemma}[Theorems 1 and 4, \cite{connell1963group}]\label{QF-group ring}
For a unital ring $R$ and a group $G$, the group ring $R[G]$ is quasi-Frobenius $\Leftrightarrow$ $R$ is quasi-Frobenius and $G$ is finite.
\end{lemma}

\begin{theorem}{\label{global-local theorem}}
    Let $R$ be a commutative ring with identity, $\mathcal{G}$ be an ample groupoid and let $A=R\mathcal{G}$. Suppose $A$ is categorically Noetherian. Then the following are equivalent:
    \begin{enumerate}
        \item $A$ is left self-injective.
        \item $A$ is categorically left self-injective.
        \item $A$ is locally left self-injective.
        \item $R$ is quasi-Frobenius and $\mathcal{G}_x^x$ is finite for each $x \in \mathcal{G}^{(0)}$.
    \end{enumerate}
    Moreover, the given categorical Noetherian hypothesis implies that $\mathcal{G}$ is discrete and that \[A \cong \bigoplus_{\alpha \in J} M_{O_{\alpha}}(R[\G_{x_{\alpha}}^{x_{\alpha}}]).\] Therefore under the equivalent conditions, each isotropy group ring $R[\G_{x_{\alpha}}^{x_{\alpha}}]$ is quasi-Frobenius.
\end{theorem}
\begin{proof}
    $(1) \Leftrightarrow (2)$ follows by Proposition \ref{p:selfinj=catselfinj}.

    $(2) \Rightarrow (4)$. As $A$ is categorically Noetherian, by Lemma \ref{CLN-Philip}, $A \cong \bigoplus_{\alpha \in J} M_{O_{\alpha}}(R[{G_{x_{\alpha}}^{x_{\alpha}}}])$ and each $R[{G_{x_{\alpha}}^{x_{\alpha}}}]$ is left Noetherian. Again, as $A$ is categorically left self-injective, by Proposition \ref{l:sum} we obtain that each $M_{O_{\alpha}}(R[\mathcal{G}_{x_{\alpha}}^{x_{\alpha}}])$ is categorically left self-injective. So by Theorem~\ref{morita self-inj}, since $M_{O_{\alpha}}(R[\mathcal{G}_{x_{\alpha}}^{x_{\alpha}}])$ is Morita equivalent to $R[\mathcal{G}_{x_{\alpha}}^{x_{\alpha}}]$, we get that each isotropy group $R[\mathcal{G}_{x_{\alpha}}^{x_{\alpha}}]$ is categorically left self-injective. Therefore $R[\mathcal{G}_{x_{\alpha}}^{x_{\alpha}}]$ being unital, is both left self-injective and left Noetherian and hence is quasi-Frobenius. So by Lemma \ref{QF-group ring}, $R$ is quasi-Frobenius and $\mathcal{G}_x^x$ is finite, for all $x \in \mathcal{G}^{(0)}$.

    $(4) \Rightarrow (2)$. Again by Lemma \ref{CLN-Philip}, \[A \cong \bigoplus_{\alpha \in J}M_{O_{\alpha}}(R[\mathcal{G}_{x_{\alpha}}^{x_{\alpha}}]).\]
    By $(4)$, $R$ is quasi-Frobenius and every $\mathcal{G}_x^x$ is finite. Hence by Lemma \ref{QF-group ring}, $R[\mathcal{G}_{x_{\alpha}}^{x_{\alpha}}]$ is quasi-Frobenius and is therefore left self-injective. By Theorem~\ref{morita self-inj}, categorical left-injectivity is a Morita invariant property, so $M_{O_{\alpha}}(R[\mathcal{G}_{x_{\alpha}}^{x_{\alpha}}])$ is categorically left self-injective for each $\alpha \in J$. Using Proposition~\ref{l:sum}, we get that $A$ is categorically left self-injective.
    
$(3) \Rightarrow (4)$. By Lemma \ref{CLN-Philip}, $A$ is categorically Noetherian implies that $\mathcal{G}$ is discrete. Therefore, each $\{x\}$ is compact and open and so by Lemma \ref{decomlem}, $1_{\{x\}}A1_{\{x\}} \cong R[\mathcal{G}_x^x]$. As $A$ is locally left self-injective, $R[\mathcal{G}_x^x]$ is left self-injective. By Lemma \ref{CLN-Philip},  $R[\mathcal{G}_x^x]$ is left  Noetherian, for all $x \in \mathcal{G}^{(0)}$. Therefore, $R[\mathcal{G}_x^x]$ is quasi-Frobenius and hence by Lemma \ref{QF-group ring}, $R$ is quasi-Frobenius and $\mathcal{G}_x^x$ is finite.

$(4) \Rightarrow (3)$. Let $U \subseteq \mathcal{G}^{(0)}$ be compact and open. Since $\mathcal{G}$ is discrete, $U$ is finite. Therefore, $\mathcal{G}|_U$ has finitely many orbits where each of them is finite and 
\[1_U A 1_U \cong R(\G|_U) \cong \bigoplus_{i=1}^n M_{|O_i|}(R[\mathcal{G}_{x_i}^{x_i}]).\] As $R$ is quasi-Frobenius, by Lemma \ref{QF-group ring},  each $R[\mathcal{G}_{x_i}^{x_i}]$ is quasi-Frobenius. Hence by standard results on quasi-Frobenius rings,  each $M_{|O_i|}(R[\mathcal{G}_{x_i}^{x_i}])$ and therefore their direct sum is quasi-Frobenius which means that each $1_U A 1_U$ is quasi-Frobenius and is therefore left self-injective. This finally yields that $A$ is locally left self-injective.
\end{proof}

\begin{corollary}\label{corollary:noetherian=artinian}
    Let $R$ be a commutative ring with identity, $\mathcal{G}$ be an ample groupoid and $A=R\mathcal{G}$. If $A$ is left self-injective, then $A$ is categorically Noetherian $\Leftrightarrow$ $A$ is categorically Artinian.
\end{corollary}
\begin{proof}
    $(\Rightarrow)$. Since $A$ is left self-injective, Theorem \ref{global-local theorem} yields that $R$ is quasi-Frobenius and every isotropy group $\mathcal{G}_x^x$ is finite. Hence by Lemma \ref{QF-group ring}, $R[\mathcal{G}_x^x]$ is quasi-Frobenius and therefore left Artinian, for each $x \in \mathcal{G}^{(0)}$. Also $\mathcal{G}$ is discrete, so by Theorem 5.1 of \cite{philip2026categorical}, $A$ is categorically Artinian.

    $(\Leftarrow)$. This implication works even without self-injectivity of $A$. As $A$ is categorically Artinian, Theorem 5.1 of \cite{philip2026categorical} gives that $\mathcal{G}$ is discrete and each isotropy group ring $R[\mathcal{G}_x^x]$ is left Artinian. By the Hopkins-Levitzki theorem \cite[Theorem 4.15]{lam1991first}, each of these unital rings is left Noetherian. Applying \cite[Theorem 5.1]{philip2026categorical} we obtain that $A$ is categorically Noetherian.
\end{proof}

\begin{corollary}\label{invariant_subset}
    Let $R$ be a commutative ring with identity and let $\mathcal{G}$ be an ample groupoid such that $R\mathcal{G}$ is categorically Noetherian. Assume that the equivalent conditions of Theorem \ref{global-local theorem} hold. Then, for every compact, open, invariant subset $W$ of $\mathcal{G}^{(0)}$, the set $W$ is finite and 
    \[R(\mathcal G|_W) \cong \bigoplus_{i=1}^{n(W)} M_{|O_i|}(R[\mathcal{G}_{x_i}^{x_i}]) \] where $O_1, \dots , O_{n(W)}$ are the orbits contained in $W$. Moreover, every isotropy  ring $R[\mathcal{G}_{x_i}^{x_i}]$ is quasi-Frobenius. 
\end{corollary}
\begin{proof}
    By Theorem \ref{global-local theorem}, $\mathcal{G}$ is discrete. Hence every compact open subset $W \subseteq \mathcal{G}^{(0)}$ is finite. Since $W$ is invariant, $\G|_W$ is a finite disjoint union of its orbits $O_1, \dots , O_{n(W)}$. Therefore,
    \[R(\G|_W) \cong \bigoplus_{i=1}^{n(W)} M_{|O_i|}(R[\mathcal{G}_{x_i}^{x_i}]).\] Using Theorem \ref{global-local theorem} again, each isotropy group ring $R[\mathcal{G}_{x_i}^{x_i}]$ is quasi-Frobenius.
\end{proof}

\begin{remark}
    Note that under the hypotheses and equivalent conditions of Theorem \ref{global-local theorem}, if $\mathcal{G}^{(0)}$ is compact, then it is finite and $R\mathcal{G} \cong \bigoplus_{i=1}^{n} M_{|O_i|}(R[\mathcal{G}_{x_i}^{x_i}])$ a finite direct sum of matrix rings over quasi-Frobenius isotropy group rings.
\end{remark}

We end this section with an example illustrating Theorem \ref{global-local theorem}. We construct an infinite directed graph with bifurcations whose associated graph groupoid has infinitely many non-trivial orbits. We note that if $x$ is a path in a graph $E$ which ends in a sink, the corresponding isotropy group $(\G_E)_x^x$ is the trivial group. In particular, if $E$ is acyclic, then every isotropy group of the graph groupoid $\mathcal{G}_E$ is trivial.

\begin{example}
 Let $E$ be the following infinite directed graph.   
\[
\begin{tikzpicture}[>=stealth,scale=1,every node/.style={transform shape}] every node/.style={transform shape}]

\node (a10) at (0,0) {$v_{1,0}$};
\node (a11) at (3,0) {$v_{1,1}$};
\draw[->] (a10) -- node[above] {$e_{1,1}$} (a11);

\node (a20) at (0,-2) {$v_{2,0}$};
\node (a21) at (3,-2) {$v_{2,1}$};
\node (a22) at (6,-2) {$v_{2,2}$};
\draw[->] (a20) -- node[above] {$e_{2,1}$} (a21);
\draw[->] (a21) -- node[above] {$e_{2,2}$} (a22);
\draw[->] (a20) -- node[pos=0.45,left=6pt] {$f_2$} (a11);

\node (a30) at (0,-4) {$v_{3,0}$};
\node (a31) at (3,-4) {$v_{3,1}$};
\node (a32) at (6,-4) {$v_{3,2}$};
\node (a33) at (9,-4) {$v_{3,3}$};
\draw[->] (a30) -- node[above] {$e_{3,1}$} (a31);
\draw[->] (a31) -- node[above] {$e_{3,2}$} (a32);
\draw[->] (a32) -- node[above] {$e_{3,3}$} (a33);
\draw[->] (a30) -- node[pos=0.45,left=10pt] {$f_3$} (a22);

\node at (5,-5.4) {$\vdots$};

\node (an0) at (0,-7) {$v_{n,0}$};
\node (an1) at (3,-7) {$v_{n,1}$};
\node (andots) at (5,-7) {$\cdots$};
\node (ann1) at (7,-7) {$v_{n,n-1}$};
\node (ann) at (10,-7) {$v_{n,n}$};

\draw[->] (an0) -- node[above] {$e_{n,1}$} (an1);
\draw[->] (an1) -- (andots);
\draw[->] (andots) -- (ann1);
\draw[->] (ann1) -- node[above] {$e_{n,n}$} (ann);

\node at (5,-8) {$\vdots$};

\end{tikzpicture}
\]

Let $\mathcal{G}_E$ be the graph groupoid associated to $E$. The graph $E$ is acyclic and has no infinite paths. Moreover, it is row-finite since its only singular vertices are the sinks $v_{n,n}, \; \; n \geq 1$. Hence every path is finte and it terminates in one of these sinks. The paths contained in the $nth$-row and terminating at $v_{n,n}$ are $v_{n,n}, \;  e_{n,n}, \;  e_{n,n-1}e_{n,n}, \;  \dots, \; e_{n,1}e_{n,2} \dots e_{n,n}.$ In addition, the path $f_{n+1}:v_{n+1,0} \to v_{n,n}$ also terminates at $v_{n,n}$. Therefore the set $O_n$ of all paths terminating at $v_{n,n}$ is of cardinality $n+2$. As two paths in a graph groupoid lie in the same orbit when they are tail equivalent, we get that the set of orbits of $\mathcal{G}_E$ is precisely $\{O_n:\; n \geq 1\}$. Thus $\mathcal{G}_E$ has infinitely many orbits and every orbit is nontrivial. Since $E$ is acyclic, the isotropy group at every unit of $\mathcal{G}_E$ is trivial. Hence $\mathcal{G}_E$ is a discrete ample groupoid. 

Therefore if $K$ is a field, using the orbit decomposition for a discrete groupoid, 
\[K\mathcal{G}_E \; \cong \; \bigoplus_{n \geq 1} M_{|O_n|}(K) \; = \bigoplus_{n \geq 1} M_{n+2}(K)\]

Since $K$ is quasi-Frobenius, $\mathcal{G}_E$ is discrete and every isotropy group is finite, combining Lemma~\ref{CLN-Philip} and Theorem~\ref{global-local theorem} we obtain that $k\mathcal{G}_E$ is categorically Noetherian and categorically left self-injective. As $\mathcal{G}_E^{(0)}$ is infinite and discrete, therefore it is not compact and so $k\mathcal{G}_E$ is non-unital.
\end{example}

\section{Self-injective Steinberg Algebras over an  Infinite Ring}\label{sec:st-alg-infinite}
In this section we do not assume that our base unital ring $R$ is commutative. 

The following theorem is well known~\cite{RenaultG}. 

\begin{theorem}\label{t:group.ring}
A group ring $RG$ is self-injective if and only if $R$ is self-injective and $G$ is finite.
\end{theorem}

The theorem holds more generally for inverse monoids~\cite{Kozuhov}.

\begin{proposition}
    Let $R$ be a ring with local units and $e\in R$ an idempotent such that $Re$ is a flat right $eRe$-module.  If $M$ is an injective unitary left $R$-module, then $eM$ is an injective $eRe$-module.
\end{proposition}
\begin{proof}
    We have natural isomorphisms of functors \[\mathrm{Hom}_{eRe}(-,eM)\cong \mathrm{Hom}_{eRe}(-,\mathrm{Hom}_R(Re,M))\cong \mathrm{Hom}_R(Re\otimes_{  eRe} -,M)\] and the rightmost functor is exact by injectivity of $M$ and flatness of $Re$.
\end{proof}

\begin{corollary}\label{c:corner.inj}
    If $R$ is a categorically left self-injective ring with local units and $e\in R$ is an idempotent such that $Re$ is a flat right $eRe$-module, then $eRe$ is left self-injective.  This applies, in particular, if $e$ is full.
\end{corollary}
\begin{proof}
    Since $R$ is categorically left self-injective, $Re$  is an injective $R$-module.   Therefore, $eRe$ is an injective $eRe$-module by the above proposition.  The final statement follows because if $e$ is full, then $M\mapsto Me$ is an equivalence between the category of right $R$-modules and right $eRe$-modules.  Since $R$ is a flat right $R$-module, it follows that $Re$ is a flat right $eRe$-module.
\end{proof}

If $X$ is a space with a basis of compact open Hausdorff sets and $R$ is a ring, then $RX$ denotes the $R$-submodule of $R^X$ spanned by characteristic functions of compact open Hausdorff subsets of $X$.   If $X$ is Hausdorff, this is just $C_c(X,R)$ and if $X$ is discrete, this is a free $R$-module with basis $X$.  By~\cite[Corollary~2.3]{XLi25} one has that $R\otimes_{\mathbb Z} \mathbb ZX\cong RX$ via the natural map $r\otimes 1_U\mapsto r1_U$.  Note that we are using similar notation for two different things.  When $\mathcal G$ is an ample groupoid, then $R\mathcal G$ is an $R$-module that is spanned by the compact open bisections.  It also has a convolution product and hence carries the additional structure of a ring.

A right $\mathcal G$-space is a space $X$ with an anchor map $d\colon X\to \mathcal G^{(0)}$ and an action map $X\times_{\mathcal G^{(0)}}\mathcal G\to X$, written $(x,g)\mapsto xg$ such that $d(xg) =d(g)$, $xd(x)=x$ and $x(gh) = (xg)h$ whenever the products are defined.  If $X$ has a basis of compact open Hausdorff sets, then $RX$ becomes a right $R\mathcal G$-module via \[hf(x) = \sum_{d(g)=p(x)}h(xg^{-1})f(g)\] for $h\in RX$ and $f\in R\mathcal G$.     One can define dually left $\mathcal G$-spaces and their associated left modules.

A right $\mathcal G$-space $X$ is \emph{basic}~\cite{AKM22} if the natural map $X\times_{\mathcal G^{(0)}} \mathcal G\to X\times_{X/\mathcal G} X$ given by $(x,g)\mapsto (x,xg)$ is a homeomorphism.  Miller~\cite[Proposition~2.8]{Miller2025Ample} proves that if $X$ is a basic right $\mathcal G$-space and the anchor map is a local homeomorphism, then $\mathbb ZX$ is a flat right $\mathbb Z\mathcal G$-module.  By~\cite[Corollary~5.2]{steinberg2026homologicalcharacterizationafgroupoids} it then follows that $RX\cong R\otimes_{\mathbb Z} \mathbb ZX$ is a flat right $R\mathcal G$-module.

\begin{proposition}\label{p:flat}
    Let $\mathcal G$ be an ample groupoid and $U\subseteq \mathcal G^{(0)}$ a compact open subset.  Then $R\mathcal G_U$ is a flat right $R\mathcal G|_U$-module.
\end{proposition}
\begin{proof}
    By the discussion in the previous paragraph, we just need to show that the right action of $\mathcal G|_U$ on $\mathcal G_U$ via multiplication is basic (note that the anchor map is just the domain map, which is a local homeomorphism).   That means we need $\mathcal G_U\times_U\mathcal G|_U\to \mathcal G_U\times_{\mathcal G_U/\mathcal G|_U}\mathcal G_U= \mathcal G_U\times_{r(G_U)} \mathcal G_U$ given by $(g,h)\mapsto (g,gh)$ is a homeomorphism.  But this has inverse $(g,h)\mapsto (g,g^{-1}h)$.
\end{proof}

It follows from Proposition~\ref{p:flat} and Corollary~\ref{c:corner.inj} that if $R\mathcal G$ is categorically left self-injective, then it is locally left self-injective.  Indeed, if $U\subseteq \mathcal G^{(0)}$ is compact open, then $R\mathcal G_U=R\mathcal G1_U$ and $R\mathcal G|_U=1_UR\mathcal G1_U$.

\begin{lemma}\label{l:multiplier}
    Let $U\subseteq \mathcal G^{(0)}$ be open.  Then $R\mathcal G_U$ is a left ideal and if $g\colon U\to R$ is continuous with respect to the discrete topology on $R$, then $\theta\colon R\mathcal G_U\to R\mathcal G$ given by \[\theta(f)(\gamma) = f(\gamma)g(d(\gamma))\] is a left $R\mathcal G$-module homomorphism.
\end{lemma}
\begin{proof}
    The left ideal statement is immediate.  For the second statement, we first show that $\theta$ is well defined.  It
    suffices to check that if $V\subseteq\mathcal G$ is a compact open bisection, then $\theta(1_V)\in R\mathcal G$.  Let us put $U_r = g^{-1}(r)$.  Then the $U_r$ are pairwise disjoint clopen sets, and so by compactness of $d(V)$ there exist finitely many $r\in R$, say $r_1,\ldots, r_n\in R$, with $d(V)\cap U_{r}\neq \emptyset$.  Then since the $U_{r_i}$ are pairwise disjoint clopen sets, the $V(d(V)\cap U_{r_i})$ are pairwise disjoint compact open bisections, for $i=1,\ldots, n$, with union $V$.  Moreover, $\theta(1_V) = \sum_{i=1}^n r_i1_{V(d(V)\cap U_{r_i})}$. 
     
    We now check that $\theta$ is a module homomorphism.  Let $a\in R\mathcal G$ and $f\in R\mathcal G_U$.  Then 
     \begin{align*}
     \theta(af)(\gamma) &= af(\gamma)g(d(\gamma)) = \sum_{r(\beta)=r(\gamma)}a(\beta)f(\beta^{-1} \gamma)g(d(\gamma)) =\sum_{r(\beta)=r(\gamma)}a(\beta)f(\beta^{-1} \gamma)g(d(\beta^{-1}\gamma)) = a\theta(f)(\gamma)
     \end{align*}
    as required.
\end{proof}

The proof of the Theorem~\ref{thm:sifinite} below is inspired by~\cite{Kozuhov}, but is also similar to the proof of~\cite[Corollary 24.2]{Pierce67}. First we present a lemma that we use in the proof.  It generalises \cite[Lemma~2.9]{philip2026categorical} by relaxing the requirement that $R$ be  a \emph{commutative} ring.

\begin{lemma}\label{lem:directproduct}
    Suppose $R$ is a ring with unit and $\mathcal G$ is an ample groupoid. If the topology on $\mathcal G$ is discrete, then
\[R \mathcal G=\oplus_{\alpha \in J} R\mathcal G_{|O_\alpha}=
\oplus_{\alpha \in J} M_{{O}_{\alpha}}(R\mathcal{G}_{x_{\alpha}}^{x_{\alpha}})\]
where J is an index set for the orbits of $\mathcal G$, $O_\alpha$ is the $\alpha$-th orbit, $x_{\alpha}$ is a representative unit of $O_{\alpha}$, and $\mathcal{G}_{x_{\alpha}}^{x_{\alpha}}$ is the isotropy group at $x_{\alpha}$.
\end{lemma}
\begin{proof}
    This is proved in the case of a discrete groupoid with a single orbit under the assumption the base ring is a field in~\cite[Proposition~5.3]{CSvW20},  but the proof works over any base ring.  The general case then follows from Lemma~\ref{decomlem}.
\end{proof}

\begin{theorem}\label{thm:sifinite}
    Let $\mathcal G$ be a not necessarily Hausdorff ample groupoid with compact unit space and $R$ an infinite unital ring. Then $R\mathcal G$ is left self-injective if and only if $R$ is left self-injective and $\mathcal G$ is finite.  
\end{theorem}
\begin{proof} 

If $R$ is left self-injective and $\mathcal G$ is finite, then since the unit space is Hausdorff, the unit space is discrete.  Since $\mathcal G$ is ample, it is locally homeomorphic to a discrete space.  Thus singletons in $\mathcal G$ are open and hence $\mathcal G$ is discrete as well.  Now $R\mathcal G$ is isomorphic to a finite direct product of finite degree matrix algebras over group algebras of finite groups over $R$ by Lemma~\ref{lem:directproduct}.  Thus $R\mathcal G$ is left  self-injective.

Assume that $R\mathcal G$ is left self-injective.  
First we show that $\mathcal G^{(0)}$ is finite.  
It suffices to show that $\mathcal G^{(0)}$ has no infinite strictly ascending chain of compact open subsets by~\cite[Lemma~3.2]{steinberg2018chain}.  

Let $\emptyset=U_0\subsetneq U_1\subsetneq U_2\subsetneq \cdots$ be an ascending chain of compact open subsets of $\mathcal G^{(0)}$.  Let $U=\bigcup_{i=1}^{\infty}U_i$; note that $U$ is open. 

Let $I=R\mathcal G_U$; it is a left ideal by Lemma~\ref{l:multiplier}.

By Baer's criterion for injectivity, given a homomorphism $\theta\colon I\to R\mathcal G$, there is an extension to $R\mathcal G$.  Since $R\mathcal G$ is unital, any homomorphism from $R\mathcal G$ to $R\mathcal G$ is given by right multiplication by some element of $R\mathcal G$. This means there is $h\in R\mathcal G$ such that $\theta(f) = fh$ for all $f\in I$.

If $f\in R\mathcal G$, then put $v(f)$ equal to the number of distinct nonzero values taken on by $f$.

Choose $\lambda_1,\lambda_2,\ldots$ distinct nonzero elements of $R$.  

Define $g\colon U\to R$ by \[g(x)= \lambda_i,\  \text{if}\ x\in U_i\setminus U_{i-1}\]
Note that $g$ is continuous since the $U_j$ are clopen in $U$.

Define $\theta\colon I\to R\mathcal G$ as in Lemma~\ref{l:multiplier}. Let $h\in R\mathcal G$ with $\theta(f)=fh$ for all $f\in I$.   
Notice that $1_{U_n}h$ is the restriction of $h$ to $\mathcal G^{U_n}$, and so $v(1_{U_n}h)\leq v(h)$.  On the other hand, if $z_j\in U_{j}\setminus U_{j-1}$ with $1\leq j\leq n$, then $(1_{U_n}h)(z_j) =\theta(1_{U_n})(z_j)= 1_{U_n}(z_j)g(z_j)=\lambda_j$.  These are $n$ distinct nonzero values by choice of the $\lambda_i$. Thus, $n\leq v(1_{U_n}h)\leq v(h)$ for all $n\geq 1$, contradicting that $v(h)<\infty$ since $h\in R\mathcal G$.  Thus $\mathcal G^{(0)}$ must be finite.  It follows that $\mathcal G$ is discrete.

Now $\mathcal G$ is isomorphic to a finite direct product of finite degree matrix algebras over its isotropy group algebras, one per orbit, by discreteness of $\mathcal G$ and finiteness of $\mathcal{G}^{(0)}$.  Hence, since left self-injectivity passes to direct factors and full corners, it follows that the isotropy group algebras are left self-injective.  Therefore, $R$ is left self-injective and each isotropy group of $\mathcal G$ is finite by Theorem~\ref{t:group.ring}. Thus $\mathcal G$ is finite.
\end{proof}

\begin{corollary}\label{c:infinite.units}
    Let $\mathcal G$ be a not necessarily Hausdorff ample groupoid and $R$ an infinite unital ring.  Then $R\mathcal G$ is categorically left self-injective if and only if $R$ is left  self-injective,  $\mathcal G$ is discrete and each isotropy group of $\mathcal G$ is finite.
\end{corollary}
\begin{proof}
    For sufficiency, note that for each isotropy group $\mathcal G^x_x$, we have $R\mathcal G^x_x$ is left self-injective.   The result now follows from Proposition~\ref{l:sum} and Theorem ~\ref{morita self-inj} noting that $R\mathcal G$ by discreteness is isomorphic to a direct sum of matrix algebras, one per orbit, over isotropy group algebras by Lemma~\ref{lem:directproduct}.  

    For necessity, first observe that $\mathcal G^{(0)}$ must be discrete.  Indeed, let $x\in \mathcal G^{(0)}$ and choose a compact open subset $U$ with $x\in U$.  Then $R\mathcal G|_U=1_UR\mathcal G1_U$ is left self-injective by Corollary~\ref{c:corner.inj}, being a corner with $R\mathcal G1_U=R\mathcal G_U$ flat as a right $1_UR\mathcal G1_U$-module by Proposition~\ref{p:flat}, and $\mathcal G|_U$ has compact unit space $U$.  By the previous theorem, $U$ is finite.  We conclude that $x$ is an isolated point.  Since $\mathcal G^{(0)}$ is discrete, so is $\mathcal G$.   Thus $R\mathcal G$ is a direct sum of matrix algebras, one per orbit, over the group algebras of the isotropy groups  again by Lemma~\ref{lem:directproduct}.  Since categorical left self-injectivity passes to direct summands and to full corners, we deduce that each isotropy group algebra is left  self-injective.  Therefore, $R$ is left self-injective and each isotropy group is finite by Theorem~\ref{t:group.ring}.  
\end{proof}

\begin{corollary}\label{c:categorically.self.inj.infinite}
    Let $\mathcal G$ be a not necessarily Hausdorff ample groupoid and $R$ an infinite left Noetherian ring with unit.  Then $R\mathcal G$ is  left self-injective if and only if $R$ is left self-injective,  $\mathcal G$ is discrete and each isotropy group of $\mathcal G$ is finite.
\end{corollary}
\begin{proof}
    Necessity follows from Corollary~\ref{c:infinite.units} since left self-injective implies categorically left self-injective.  Sufficiency follows because $R\mathcal G$ is categorically Noetherian by~\cite{philip2026categorical}, and hence left self-injectivity coincides with categorical left self-injectivity, and so Corollary~\ref{c:infinite.units} applies.
\end{proof}

Note that the right-to-left implication in Corollary~\ref{c:infinite.units} holds without $R$ being an infinite ring. However, if we drop the condition that $R$ is infinite, there are categorically self-injective Steinberg algebras of non-discrete ample groupoids.  In fact, Pierce~\cite[Corollary~24.2]{Pierce67} proves the following theorem.  Recall that a space is extremally disconnected if the closure of any open set is open.  A compact, Hausdorff and totally disconnected space is extremally disconnected if and only if its Boolean algebra of compact open subsets is complete.

\begin{theorem}[Pierce,~{\cite[Corollary~24.2]{Pierce67}}]
    Let $K$ be a field and $X$ an infinite compact, Hausdorff and totally disconnected space.  Then $C(X,K)$ is self-injective if and only if $K$ is finite and $X$ is extremally disconnected.
\end{theorem}

It follows that if $X$ is an infinite discrete set, then $C(\beta X,K)$ is self-injective for any finite field $K$ as the Stone-\v{C}ech compactification $\beta X$ is extremally disconnected with Stone dual the power set of $X$, which is complete. This is, of course, the Steinberg algebra of $\beta X$, viewed as an ample groupoid, over the field $K$.

It turns out that part of Pierce's argument from~\cite[Proposition~24.1]{Pierce67} can be generalized to Hausdorff groupoids.

\begin{proposition}\label{p:stonean}
Let $\mathcal G$ be a Hausdorff ample groupoid and $R$ a unital ring with $\mathcal G^{(0)}$ compact.  If $R\mathcal G$ is left self-injective, then $\mathcal G^{(0)}$ is extremally disconnected.        
\end{proposition}
\begin{proof}
    Since $\mathcal G$ is Hausdorff, we have that $\mathcal G^{(0)}$ is clopen and $R\mathcal G$  consists of the continuous functions with compact support where $R$ has the discrete topology. Moreover, if $f\in R\mathcal G$, then $\mathrm{supp}(f)=f^{-1}(R\setminus \{0\})$ is compact and open, hence clopen.  Let $U\subseteq \mathcal G^{(0)}$ be open.  Let $V = (X\setminus \overline U)\cup U$.  Then $V$ is open and $R\mathcal G_V$ is a left ideal of $R\mathcal G$.  Since $U$ is a clopen subset of $V$, the mapping $\theta\colon R\mathcal G_V\to R\mathcal G$ given by $\theta(f) = f|_{\mathcal G_U}$ is a left $R\mathcal G$-module homomorphism by Lemma~\ref{l:multiplier} applied to $g=1_U$.   By left self-injectivity of $R\mathcal G$, there is $g\in R\mathcal G$ with $\theta(f) = fg$.   We claim $\overline U=\mathrm{supp}(g)\cap \mathcal G^{(0)}$.  It will then follow that $\overline{U}$ is open.   Indeed, if $x\in U$, then choose $W\subseteq U$ compact open containing $x$.  Then $1 = 1_W(x) = \theta(1_W)(x) = 1_W(x)g(x)=g(x)$.   Thus $x\in \mathrm{supp}(g)\cap \mathcal G^{(0)}$.  It follows that $U\subseteq \mathrm{supp}(g)\cap\mathcal G^{(0)}$ and hence $\overline U\subseteq \mathrm{supp}(g)\cap \mathcal G^{(0)}$.  If $x\notin \overline{U}$, choose $W\subseteq X\setminus \overline{U}$ with $x\in W$.  Then $0=\theta(1_W)(x) = 1_W(x)g(x) = g(x)$.  Thus $x\notin \mathrm{supp}(g)$.  This completes the proof that $\overline{U} = \mathrm{supp}(g)\cap \mathcal G^{(0)}$ is open.
\end{proof}

The proof of the next corollary is similar to the proof of Corollary~\ref{c:categorically.self.inj.infinite}.

\begin{corollary}\label{c:clsi.second_countable}
    Let $\mathcal G$ be a Hausdorff ample groupoid and $R$ a unital ring.  Suppose, additionally, that $\mathcal G^{(0)}$ is second countable.  Then $R\mathcal G$ is categorically left self-injective if and only if $R$ is left  self-injective,  $\mathcal G$ is discrete and each isotropy group of $\mathcal G$ is finite.
\end{corollary}
\begin{proof}
    For sufficiency, note that for each isotropy group $\mathcal G^x_x$, we have $R\mathcal G^x_x$ is left self-injective.   The result now follows from Proposition~\ref{l:sum} and Theorem ~\ref{morita self-inj} noting that $R\mathcal G$ by discreteness is isomorphic to a direct sum of matrix algebras, one per orbit, over isotropy group algebras by Lemma~\ref{lem:directproduct}.  

    For necessity, first we show that $\mathcal G^{(0)}$ must be discrete.  For suppose that $x\in \mathcal G^{(0)}$ and choose a compact open subset $U$ with $x\in U$.  Then $R\mathcal G|_U=1_UR\mathcal G1_U$ is left self-injective by Corollary~\ref{c:corner.inj}, being a corner with $R\mathcal G1_U=R\mathcal G_U$ flat as a right $1_UR\mathcal G1_U$-module by Proposition~\ref{p:flat}, with compact unit space $U$.  Clearly, $U$ is second countable.  It also is extremally disconnected by Proposition~\ref{p:stonean}. Therefore, the Boolean algebra of clopen subsets of $U$ is complete; but it is also countable by second countability of $\mathcal G^{(0)}$.   A result of Pierce~\cite{Pierce58} shows that an infinite complete Boolean algebra $B$ satisfies $|B|^{\aleph_0}=|B|$, and hence is uncountable.  It follows that $U$ has finitely many clopen sets, and thus is finite (hence discrete). Therefore, $\{x\}$ is open. Since $\mathcal G^{(0)}$ is discrete, so is $\mathcal G$.   Thus $R\mathcal G$ is a direct sum of matrix algebras, one per orbit, over the group algebras of its isotropy groups by Lemma~\ref{lem:directproduct}.  Since categorical left self-injectivity passes to direct summands and to full corners, we deduce that each isotropy group algebra is left  self-injective.  Therefore, $R$ is left self-injective and each isotropy group is finite by the group ring result.  
\end{proof}

\section*{Acknowledgements}
The first three authors are grateful to Prof. Huanhuan Li (Anhui University, China) and CIMPA for organising the 2025 CIMPA school in Hefei, where they met and this work began. The fourth author was supported in part by the NSF grant DMS-2452324, the Australian Research Council Grant DP230103184, and Marsden Fund Grant MFP-VUW2411.

\printbibliography
\end{document}